\documentclass[a4paper, 11pt]{amsart} 
\usepackage[
  margin=1.9cm,
  includefoot,
  footskip=30pt,
]{geometry}
\usepackage{amsmath,amssymb,amscd}
\usepackage{amsfonts}
\usepackage[english]{babel}
\usepackage[leqno]{amsmath}
\usepackage{amssymb,amsthm}
\usepackage{mathrsfs} 
\usepackage{amscd}
\usepackage{enumerate}
\usepackage{epsfig}
\usepackage{color}
\usepackage{relsize}
\usepackage{layout}
\usepackage[usenames,dvipsnames]{xcolor}
\usepackage[backref=page]{hyperref}
\usepackage{tikz}
\hypersetup{
 colorlinks,
 citecolor=Green,
 linkcolor=Red,
 urlcolor=Blue}
\usepackage[matrix,arrow,tips,curve]{xy}
\input{xy}
\xyoption{all}
\definecolor{darkgreen}{rgb}{0.0, 0.7, 0.0}
\definecolor{purple}{rgb}{0.5, 0.0, 0.5}
\definecolor{red}{rgb}{0.8, 0.2, 0.0}

\newtheorem{thm}{Theorem}[section]
\newtheorem{bthm}{Theorem}
\newtheorem{bcor}{Corollary}
\newtheorem{lemma}[thm]{Lemma}

\numberwithin{equation}{section}
\theoremstyle{definition}

\theoremstyle{remark}
\newtheorem{remark}[thm]{Remark}

\newcommand{\Z}{\mathbb{Z}}
\newcommand{\C}{\mathbb{C}}
\newcommand{\Q}{\mathbb{Q}}

\newcommand{\uc}{\rm uc}

\def \P{\mathbb{P}}

\def \F{\mathcal F}

\def \E{\mathcal E}

\def\O{\mathcal O}

\def\M0{\mathcal M^0}

\newcommand{\ShEnd}{{\mathcal{E}nd}}

\newcommand{\ch}{\operatorname{ch}}
\newcommand{\td}{\operatorname{td}}

\definecolor{CorrectionRed}{RGB}{200,0,0}

\begin{document} 

\title[A lower bound on the Ulrich complexity of some complete intersections]{A lower bound on the Ulrich complexity of some complete intersections}

\author[A.F. Lopez, Y. Takahashi]{Angelo Felice Lopez and Yuta Takahashi}

\address{\hskip -.43cm Angelo Felice Lopez, Dipartimento di Matematica e Fisica, Universit\`a di Roma
Tre, Largo San Leonardo Murialdo 1, 00146, Roma, Italy. e-mail {\tt angelo.lopez@uniroma3.it}}

\address{\hskip -.43cm Yuta Takahashi, Department of Mathematics, Faculty of Science and Engineering, Chuo University. 1-13-27 Kasuga, Bunkyo-ku, Tokyo 112-8551, Japan. email: {\tt yuta0630takahashi0302@gmail.com}}

\thanks{The first author is partially supported by the GNSAGA group of INdAM. The second author would like to thank JST SPRING for its financial support (Japan Grant Number JPMJSP2170).}


\begin{abstract}
We obtain divisibility bounds for the ranks of Ulrich bundles on smooth complete intersections and deduce lower bounds on their Ulrich complexity. We also treat complete intersections of three quadrics.
\end{abstract}

\maketitle

\section{Introduction}

Let $X\subset\P^N$ be a smooth complex \color{black} projective variety of dimension $n$, endowed with the hyperplane bundle $\O_X(1)$. A vector bundle $\E$ on $X$ is called \emph{Ulrich} if
$$H^i(X,\E(-j))=0 \qquad \text{for every } i \ge 0 \text{ and } 1 \le j \le n.$$
Equivalently, the sheaf associated with $\E$ on the ambient projective space has a linear locally free resolution. This strong cohomological condition relates the geometry of vector bundles to the theory of maximal Cohen--Macaulay modules, as well as to linear determinantal representations and Chow forms; see, for example, \cite{es,b}.

Two basic questions are whether a given polarized variety carries an Ulrich bundle and, if it does, how small the rank of such a bundle can be. The existence question, that has recently been shown not to hold in general \cite{a1, a2, l}, has a positive answer for smooth complete intersections by the work of Herzog, Ulrich and Backelin \cite{hub}. The second question is more quantitative: the \emph{Ulrich complexity} $\uc(X)$ is the least rank of an Ulrich bundle on $X$, following the viewpoint developed by Bl\"aser, Eisenbud and Schreyer \cite{bes}. 

The rank problem is particularly interesting in relation to the Buchweitz--Greuel--Schreyer conjecture for hypersurfaces, which predicts exponential lower bounds in relevant smooth cases; see \cite{bes} for its formulation in terms of Ulrich complexity. More recently, Lopez and Raychaudhury \cite{lr} established non-existence results for low-rank Ulrich bundles on complete intersections under suitable hypotheses on dimension and generality. In a complementary direction, Lopez, Raychaudhury and Takahashi \cite{lrt} obtained lower bounds for the Ulrich complexity of hypersurfaces. These results suggest looking for restrictions on the rank that reflect not only the dimension but also the defining degrees of a complete intersection.

In the present paper we use the prime divisors of the multidegree $(d_1,\ldots,d_c)$ to obtain such restrictions. Our main result applies when a prime number divides exactly one of the defining degrees. It combines the linear resolution of an Ulrich bundle with Grothendieck--Riemann--Roch and the integrality of Euler characteristics; the resulting expressions are studied by means of $p$-adic valuations. The argument also yields a lower bound for the Ulrich complexity, as follows

\begin{bthm}
\label{uc}
Let $c \in \Z, c \ge 1$ and let $d_i \in \Z, d_i \ge 2$ for $1 \le i \le c$. Let $X \subset \P^{n+c}$ be a smooth complete intersection of type $(d_1, \ldots, d_c)$ and dimension $n \ge 2$. Assume that there exists a prime number $p$ and an $s \in \{1,\ldots c\}$ such that $p \mid d_s, p \nmid d_u$ for all $1 \le u \le c, u \ne s$. Set
$$e_{p,n}=\left\lceil\frac{\big\lfloor \frac{n}{p-1} \big\rfloor-\nu_p(d_s)}{2}\right\rceil$$
and let
$$P_n(X)=\left\{p \ \hbox{prime number such that} \ p \mid d_s, p \nmid d_u, 1 \le u \le c, u \ne s \ \hbox{and} \ \nu_p(d_s) < \left\lfloor \frac{n}{p-1} \right\rfloor\right\}.$$
Let $\E$ be a rank $r$ Ulrich bundle on $X$. The following hold:
\begin{enumerate}[(a)] 
\item Assume that either $n$ is odd, or $n$ is even and $X$ is very general and not of type $(2), (2,2)$ or, when $n=2$, not of type $(3)$. Then $\prod\limits_{p \in P_n(X)} p^{e_{p,n}}$ divides r and
$${\uc(X)} \ge \prod\limits_{p \in P_n(X)} p^{e_{p,n}}.$$
\item Assume that $n \ge 4$ is even. Then $\prod\limits_{p \in P_{n-1}} p^{e_{p,n-1}}$ divides r and
$${\uc(X)} \ge \prod\limits_{p \in P_{n-1}(X)} p^{e_{p,n-1}}.$$
\end{enumerate}
\end{bthm}

The method of proof of the above theorem also yields a lower bound for the complete intersection of three quadrics.

\begin{bcor}
\label{222}
Let $X \subset \P^{n+3}$ be a smooth complete intersection of three quadrics and dimension $n \ge 5$. Let $\E$ be a rank $r$ Ulrich bundle on $X$. Then $2^{2\lfloor \frac{n-1}{4} \rfloor-1}$ divides $r$ and
$$\uc(X) \ge 2^{2\lfloor \frac{n-1}{4} \rfloor-1}.$$
\end{bcor}

\color{black} 
\section{Remarks on Theorem \ref{uc}}

We prove some remarks on the lower bounds in the theorem.

Note that, by Lemma \ref{calc1}, $\nu_p(d_s) < d_s$. Hence, if $d_s \le \big\lfloor \frac{n}{p-1} \big\rfloor$ and  
$$P'=\left\{p \ \hbox{prime number such that} \ p \mid d_s, p \nmid d_u, 1 \le u \le c, u \ne s \ \hbox{and} \ d_s \le \left\lfloor \frac{n}{p-1} \right\rfloor\right\}$$
then Theorem \ref{uc} gives, under the hypotheses in (a), that $\prod\limits_{p \in P'} p^{{\left\lceil\frac{\big\lfloor \frac{n}{p-1} \big\rfloor-d_s+1}{2}\right\rceil}}$ divides $r$ and 
$${\uc(X)} \ge \prod\limits_{p \in P'} p^{{\left\lceil\frac{\big\lfloor \frac{n}{p-1} \big\rfloor-d_s+1}{2}\right\rceil}}.$$

In the special case in which $\nu_p(d_s)=1$, we claim that 
\begin{equation}
\label{bd}
e_{p,n}=\left\lceil\frac{\big\lfloor \frac{n}{p-1} \big \rfloor-1}{2}\right\rceil=\left\lfloor\frac{n}{2(p-1)}\right\rfloor.
\end{equation}
Indeed, set
$$q=\left\lfloor\frac{n}{p-1}\right\rfloor.$$
If $q$ is even, we can write $q=2h$ and $\lceil\frac{q-1}{2}\rceil=\left\lceil h-\frac12\right\rceil=h.$
If $q$ is odd, we can write $q=2h+1$ and $\lceil\frac{q-1}{2}\rceil =\lceil h\rceil=h$.
Now write $n=q(p-1)+v$, where $0 \leq v < p-1$. Then
$$\frac{n}{2(p-1)}=\frac q2+\frac{v}{2(p-1)}, \ \hbox{with} \ 0 \le \frac{v}{2(p-1)}<\frac{1}{2}.$$
If $q=2h$, $\frac{n}{2(p-1)} \in [h,h+1/2)$. If $q=2h+1$, $\frac{n}{2(p-1)} \in [h+1/2,h+1)$. In both cases,  
$\lfloor\frac{n}{2(p-1)}\rfloor=h=\lceil\frac{q-1}{2}\rceil$ and this proves \eqref{bd}.

Set $P''=\{p\in P_n(X):\nu_p(d_s)=1\}$.

Then Theorem \ref{uc} gives, under the hypotheses in (a), that $\prod\limits_{p \in P''} p^{\lfloor \frac{n}{2(p-1)}\rfloor}$ divides $r$ and 
$${\uc(X)} \ge \prod\limits_{p \in P''} p^{\lfloor \frac{n}{2(p-1)}\rfloor}.$$

For example, if $n \ge 3$ is odd and $X \subset \P^{n+1}$ is a smooth hypersurface of degree $d \ge 2$ such that $\nu_2(d)=1$ (that is if $d=2d', d'$ odd), then $\uc(X) \ge 2^{\frac{n-1}{2}}$. This is the bound predicted by the Buchweitz, Greuel and Schreyer conjecture.

\section{$p$-adic valuations}

In this section we prove several technical lemmas about $p$-adic valuations of the coefficients involved in the calculation of the Euler characteristic of the sheaf of endomorphisms of an Ulrich bundle.

Let $p$ be a prime number. For any $a \in \Z, a \ne 0$, denote by $\nu_p(a)$ the largest integer $v \ge 0$ such that $p^v$ divides $a$. We consider the usual $p$-adic valuation
$$\nu_p: \Q \to \Z \cup \{\infty\}$$
given by $\nu_p(a/b)=\nu_p(a)-\nu_p(b)$ for $a,b\ne0$, with $\nu_p(0)=\infty$. The corresponding valuation ring is the localization $\Z_{(p)}$. 

We will often use the following well-known fact (see for example \cite[Chapt.~1, Lemma 1]{se}).
\begin{remark}
\label{min}
Let $q_1, \ldots, q_m \in \Q$. Then
$$\nu_p(q_1+\ldots+q_m) \ge \min\{\nu_p(q_i), 1 \le i \le m\}.$$
Moreover, if $\nu_p(q_1) < \nu_p(q_i)$ for all $2 \le i \le m$, then 
$$q_1+\ldots+q_m \ne 0$$ and 
$$\nu_p(q_1+\ldots+q_m)=\nu_p(q_1).$$
\end{remark}

We have the following elementary facts.

\begin{lemma}
\label{calc1}
Let $a \in \Z$ with $a \ge 2$. Let $p$ be a prime number such that $p \mid a$. Then $\nu_p(a) \le a-1$.
\end{lemma}
\begin{proof}
First note that $p^m \ge m+1$ for $m \in \Z, m \ge 1$. Indeed, for $m=1$ we have that $p^m \ge m+1$ holds since $p \ge 2$. For $m \ge 2$, by induction, $p^m=p(p^{m-1}) \ge pm \ge 2m \ge m+1$. Now, $\nu_p(a) \ge 1$, hence $a \ge p^{\nu_p(a)} \ge \nu_p(a)+1$.
\end{proof}

Next, we consider some special rational numbers.

\begin{lemma}
\label{beta}
Let $a \in \Z, a \ge 2$ and, for each $1 \le \ell \le a-1$, set
\begin{equation}
\label{betaa}
\beta_{a,\ell}=\frac{(-1)^{\ell}}{\ell+1}\binom{a-1}{\ell}.
\end{equation}
Then, the following identity holds in $\Q[x]$:
\begin{equation}
\label{polbetaa}
1+(1-x)+\cdots+(1-x)^{a-1}=a+\sum\limits_{\ell=1}^{a-1} a\beta_{a,\ell} x^{\ell}.
\end{equation}
Let $p$ be a prime number such that $p \mid a$. Then, for $1 \le \ell \le a-1$, we have
\begin{equation}
\label{nubeta}
\nu_p(\beta_{a,\ell}) \ge -\frac{\ell}{p-1}
\end{equation}
with equality holding if and only if $\ell=p-1$.
\end{lemma}
\begin{proof}
Setting $t=1-x$ and observing that
$$a\beta_{a,\ell}=(-1)^{\ell}\binom{a}{\ell+1}$$
we see that \eqref{polbetaa} is equivalent to the identity in $\Q[t]$:
\begin{equation}
\label{aa}
1+t+\cdots+t^{a-1}=a+\sum\limits_{\ell=1}^{a-1} (-1)^{\ell}\binom{a}{\ell+1}(1-t)^{\ell}
\end{equation}
that we prove by induction on $a$. For $a=2$, the identity holds since
$$2-(1-t)=1+t.$$
For $a \ge 3$, using induction, we have
$$\begin{aligned}
& 1+t+\cdots+t^{a-1}=a-1+\sum\limits_{\ell=1}^{a-2} (-1)^{\ell}\binom{a-1}{\ell+1}(1-t)^{\ell}+(1-(1-t))^{a-1}= 
\\ & a+\sum\limits_{\ell=1}^{a-2}(-1)^{\ell}\left(\binom{a-1}{\ell+1}+\binom{a-1}{\ell}\right)(1-t)^{\ell}+(-1)^{a-1}(1-t)^{a-1}= a+\sum\limits_{\ell=1}^{a-1} (-1)^{\ell}\binom{a}{\ell+1}(1-t)^{\ell}
\end{aligned}$$
so that \eqref{aa} is proved. Next, to see \eqref{nubeta}, observe that
\begin{equation}
\label{nubeta1}
\nu_p(\ell+1) \le \frac{\ell}{p-1}
\end{equation}
with equality holding if and only if $\ell=p-1$. Indeed, set $v =\nu_p(\ell+1)$. If $v=0$, then clearly \eqref{nubeta1} holds with strict inequality. If $v \ge 1$, we have, since $p^v \mid \ell+1$,
$$\ell \ge p^v-1=(p-1)(1+p+\ldots+p^{v-1}) \ge (p-1)v$$
with equality if and only if $v=1$ and $\ell=p-1$, showing \eqref{nubeta1}.  Using \eqref{nubeta1}, we have
\begin{equation}
\label{nubeta2}
\nu_p(\beta_{a,\ell})=\nu_p\big(\binom{a-1}{\ell}\big)-\nu_p(\ell+1) \ge -\nu_p(\ell+1) \ge -\frac{\ell}{p-1}
\end{equation}
showing \eqref{nubeta}. Now assume that $\nu_p(\beta_{a,\ell})=-\frac{\ell}{p-1}$. Then we have equality in \eqref{nubeta1} and therefore $\ell=p-1$. It remains to show that $\nu_p(\beta_{a,p-1})=-1$. To this end, since
$$\nu_p(\beta_{a,p-1})=\nu_p\big(\binom{a-1}{p-1}\big)-\nu_p(p)=\nu_p\big(\binom{a-1}{p-1}\big)-1$$
it is enough to prove that
\begin{equation}
\label{nubeta3}
\nu_p\big(\binom{a-1}{p-1}\big)=0.
\end{equation}
But 
$$\binom{a-1}{p-1}=\frac{(a-1)(a-2) \cdots (a-p+1)}{(p-1)(p-2) \cdots 1}$$ 
and all factors in the numerator and denominator are not divisible by $p$ because $p \mid a$, so that \eqref{nubeta3} holds.
\end{proof}

\begin{lemma}
\label{b}
Let $a \in \Z, a \ge 2$, let $\beta_{a,\ell}$ be as in \eqref{betaa} and consider the power series
\begin{equation}
\label{defb}
\frac{1}{1+\sum\limits_{\ell=1}^{a-1} \beta_{a,\ell} x^{\ell}}=\sum\limits_{j \ge 0} b_{a,j} x^j.
\end{equation}
Let $p$ be a prime number such that $p \mid a$. Then, $b_{a,j} \in \Q$ for all $j \ge 0$, 
\begin{equation}
\label{nub}
\nu_p(b_{a,j}) \ge-\left\lfloor\frac{j}{p-1}\right\rfloor
\end{equation}
and, for all $k \ge 0$,
\begin{equation}
\label{nub-bis}
\nu_p(b_{a,k(p-1)})=-k.
\end{equation}
\end{lemma}
\begin{proof}
To ease notation, set $\beta_{\ell}=\beta_{a,\ell}, b_j=b_{a,j}$ and $B(x)=\sum_{\ell=1}^{a-1} \beta_{\ell} x^{\ell}$. It is clear that $b_j \in \Q$ for all $j \ge 0$. Indeed, $f(x):=\frac{1}{1+\sum_{\ell=1}^{a-1} \beta_{\ell} x^{\ell}} \in \Q(x)$, hence also for the $j$-th derivative we have that $f^{(j)}(x) \in \Q(x)$, implying that $b_j=\frac{f^{(j)}(0)}{j!} \in \Q$. Note that $B(0)=0$, hence it follows by \cite[Ex.~1.1.10]{st} that the identity
$$\sum\limits_{j \ge 0} b_jx^j = \frac{1}{1+B(x)}=\sum\limits_{q \ge 0}\binom{-1}{q}B(x)^q=\sum\limits_{q \ge 0}(-1)^qB(x)^q$$
holds in $\C[[x]]$. Thus $b_0=1$, and for $j \ge 1$,
\begin{equation}
\label{nub1}
b_j=\sum\limits_{q=1}^j \sum_{\substack{1\le \ell_1, \ldots,\ell_q \le a-1\\ \ell_1+\cdots+\ell_q=j}}(-1)^q\beta_{\ell_1}\cdots\beta_{\ell_q}.
\end{equation}
For each term in this expansion, \eqref{nubeta} gives
$$\nu_p\bigl((-1)^q\beta_{\ell_1}\cdots\beta_{\ell_q}\bigr)=\sum_{i=1}^q \nu_p(\beta_{\ell_i})\\
\ge -\sum_{i=1}^q\frac{\ell_i}{p-1} =-\frac{j}{p-1}$$
hence
\begin{equation}
\label{nub2}
\nu_p\bigl((-1)^q\beta_{\ell_1}\cdots\beta_{\ell_q}\bigr) \ge \left\lceil-\frac j{p-1}\right\rceil=-\left\lfloor\frac j{p-1}\right\rfloor.
\end{equation}
The above, together with \eqref{nub1} and Remark \ref{min}, proves \eqref{nub} (because clearly $b_0=1$, hence $\nu_p(b_0)=0$). As for \eqref{nub-bis}, let $j = k(p-1)$. If $k=0$ we have seen that $\nu_p(b_0)=0$, so we assume that $k \ge 1$. It follows from \eqref{nub2} that
$$\nu_p\bigl((-1)^q\beta_{\ell_1}\cdots\beta_{\ell_q}\bigr) \ge -k$$
so that, in order to prove \eqref{nub-bis}, using again Remark \ref{min}, it remains to show that equality holds only for one summand in \eqref{nub1}. Indeed, suppose that $\nu_p((-1)^q\beta_{\ell_1}\cdots\beta_{\ell_q})=-k$ for some summand in \eqref{nub1}. Set
$$\delta_{\ell_i}=\nu_p(\beta_{\ell_i})+\frac{\ell_i}{p-1}$$
so that $\delta_{\ell_i} \ge 0$ by \eqref{nubeta}. Then
$$-k=\nu_p\bigl((-1)^q\beta_{\ell_1}\cdots\beta_{\ell_q}\bigr)=\sum_{i=1}^q \nu_p\bigl(\beta_{\ell_i})=-k+\sum_{i=1}^q\delta_{\ell_i}$$
and then $\delta_{\ell_i}=0$ for all $1 \le i \le q$. Therefore $\nu_p(\beta_{\ell_i})=-\frac{\ell_i}{p-1}$ and we have equality in \eqref{nubeta}, so that $\ell_i=p-1$ for all $1 \le i \le q$ by Lemma \ref{beta}. Since
$k(p-1)=j=\ell_1+\cdots+\ell_q=q(p-1)$, we find that $q=k$. Therefore it must be $\beta_{\ell_1} \cdots\beta_{\ell_q}=\beta_{p-1}^k$. We found that the only possible summand in \eqref{nub1} with valuation $-k$ is $(-1)^k\beta_{p-1}^k$. On the other hand, we know by \eqref{nubeta} that $\nu_p(\beta_{p-1}^k)=k\nu_p(\beta_{p-1})=-k$, and \eqref{nub-bis} is proved.
\end{proof}

\begin{lemma}
\label{c}
Let $c \in \Z, c \ge 1$ and let $d_i \in \Z, d_i \ge 2$ for $1 \le i \le c$. Consider the power series
\begin{equation}
\label{c1}
\frac{1}{\displaystyle\prod_{i=1}^c(1+(1-x)+\cdots+(1-x)^{d_i-1})}=\sum\limits_{j \ge 0}c_jx^j
\end{equation}
where $c_j \in \Q$ for all $j \ge 0$. Assume that there exists a prime number $p$ and an $s \in \{1,\ldots c\}$ such that $p \mid d_s, p \nmid d_u$ for all $1 \le u \le c, u \ne s$. Then, for all $k \ge 0$, we have that
\begin{equation}
\label{nuc}
c_{k(p-1)} \ne 0 \ \hbox{and} \ \nu_p(c_{k(p-1)})=-\nu_p(d_s)-k.
\end{equation}
\end{lemma}
\begin{proof}
As in the proof of Lemma \ref{b}, it is clear that $c_j \in \Q$ for all $j \ge 0$ because the $c_j$ are the coefficients of the power series of a rational function $f(x) \in \Q(x)$. In order to prove \eqref{nuc}, we assume for simplicity that $s=1$. Consider \eqref{betaa} and \eqref{defb} with $a=d_1$ and define, for $1 \le \ell \le d_1-1$ and $j \ge 0$,
$$\beta_{\ell}=\beta_{d_1,\ell}=\frac{(-1)^{\ell}}{\ell+1}\binom{d_1-1}{\ell}$$
and
$$b_j=b_{d_1,j}.$$ 
Then we have by \eqref{polbetaa} that
$$1+(1-x)+\cdots+(1-x)^{d_1-1}=d_1+\sum\limits_{\ell=1}^{d_1-1} d_1 \beta_{\ell} x^{\ell}$$
and \eqref{defb} becomes
\begin{equation}
\label{pr}
\sum\limits_{j \ge 0} b_j x^j = \frac{1}{1+\sum\limits_{\ell=1}^{d_1-1} \beta_{\ell} x^{\ell}}=\frac{d_1}{1+(1-x)+\cdots+(1-x)^{d_1-1}}
\end{equation}
and, in particular,
$$b_0=1.$$
Now we define the rational numbers $a_{\ell}, \ell \ge 0$ as follows:
if $c=1$ we set
$$a_0=1, a_{\ell}=0 \ \hbox{for} \ \ell \ge 1.$$
If $c \ge 2$, the $a_{\ell}$ are defined by
\begin{equation}
\label{a}
\frac{1}{\displaystyle\prod_{i=2}^c(1+(1-x)+\cdots+(1-x)^{d_i-1})}=\sum_{\ell \ge 0}a_{\ell} x^\ell
\end{equation}
so that, in particular,
$$a_0=\frac{1}{d_2 \cdots d_c}.$$
It follows that, in both cases,
\begin{equation}
\label{a0}
\nu_p(a_0)=0.
\end{equation}
We also observe that, if $c \ge 2$, then
\begin{equation}
\label{al}
\nu_p(a_{\ell}) \ge 0 \ \hbox{for} \ \ell \ge 0.
\end{equation}
Indeed, the denominator in \eqref{a} is an integer-coefficient polynomial in $x$ with constant term $d_2 \cdots d_c$. If it is written as $d_2 \cdots d_c+\sum_{k \ge 1} \gamma_k x^k$, with all $\gamma_k \in \Z$, the inverse recurrence is, for $\ell \ge 1$,
$$a_{\ell}=-\frac{1}{d_2 \cdots d_c}\sum\limits_{k=1}^{\ell}\gamma_k a_{\ell-k}.$$
Therefore, by induction, we can write, for some $w \in \Z$,
$$a_{\ell} = \frac{w}{(d_2 \cdots d_c)^{\ell+1}}$$
and this, using the assumption that $\nu_p(d_2 \cdots d_c)=0$, gives \eqref{al} since
$$\nu_p(a_{\ell})=\nu_p(w)-(\ell+1) \nu_p(d_2 \cdots d_c) \ge 0.$$ 
Now, using \eqref{c1}, \eqref{pr} and \eqref{a}, we have 
$$\sum\limits_{j \ge 0}c_jx^j = \frac{1}{\displaystyle\prod_{i=1}^c(1+(1-x)+\cdots+(1-x)^{d_i-1})}=
\frac{1}{d_1}\left(\sum_{m \ge 0}b_mx^m\right)\left(\sum_{\ell \ge 0}a_\ell x^\ell\right)$$
and therefore
\begin{equation}
\label{lec}
c_j =\frac{1}{d_1}\sum_{\ell=0}^j b_{j-\ell}a_{\ell}.
\end{equation}
Fix $j=k(p-1)$, with $k \ge 0$. 

If $k=0$, we have $c_0=\frac{1}{d_1}b_0a_0$, and then \eqref{a0} gives that $\nu_p(c_0)=-\nu_p(d_1)$, that is \eqref{nuc} is satisfied for $k=0$, since we are assuming that $s=1$.

Next, assume that $k \ge 1$. The term with $\ell=0$ in \eqref{lec} has, using \eqref{nub-bis} and \eqref{a0}, valuation
\begin{equation}
\label{l0}
\nu_p \bigl(d_1^{-1}b_{k(p-1)}a_0\bigr)=-\nu_p(d_1)+\nu_p(b_{k(p-1)})+\nu_p(a_0)=-\nu_p(d_1)-k.
\end{equation}
This proves \eqref{nuc} for $c=1$. For $c \ge 2$, by \eqref{lec}, in order to show \eqref{nuc} (for $s=1$), using Remark \ref{min}, it remains to prove that
\begin{equation}
\label{nuc2}
\nu_p(d_1^{-1}b_{j-\ell}a_{\ell}) \ge -\nu_p(d_1)-k+1 \ \ \hbox{for} \ 1 \le \ell \le k(p-1). 
\end{equation}
Now, for $1 \le \ell \le k(p-1)$, using \eqref{nub} and \eqref{al}, we have
$$\begin{aligned}
& \nu_p\bigl(d_1^{-1}b_{k(p-1)-\ell}a_\ell\bigr) =-\nu_p(d_1)+\nu_p(b_{k(p-1)-\ell})+\nu_p(a_{\ell}) \ge -\nu_p(d_1)-\left\lfloor\frac{k(p-1)-\ell}{p-1}\right\rfloor= \\
&  -\nu_p(d_1)-k+\left\lceil\frac\ell{p-1}\right\rceil \ge
-\nu_p(d_1)-k+1.
\end{aligned}$$
Hence \eqref{nuc2} is proved and so is \eqref{nuc}. 
\end{proof}

\section{Proof of Theorem \ref{uc}}

Before proving the theorem, we need to calculate the Chern character of an Ulrich bundle on a complete intersection.

\begin{lemma}
\label{ch}
Let $c \in \Z, c \ge 1$ and let $d_i \in \Z, d_i \ge 2$ for $1 \le i \le c$. Let $X \subset \P^{n+c}$ be a smooth complete intersection of type $(d_1, \ldots, d_c)$ and dimension $n \ge 2$. Assume that either $n$ is odd, or $n$ is even and $X$ is very general and not of type $(2), (2,2)$ or, when $n=2$, not of type $(3)$. Let $\E$ be a rank $r$ Ulrich bundle on $X$. Then, if $H \in H^2(X; \Q)$ is the class of a hyperplane section, we have
$$\ch(\E)=rd \prod\limits_{i=1}^c(1+e^{-H}+\cdots+e^{-(d_i-1)H})^{-1}.$$
where $d=d_1 \cdots d_c$ is the degree of $X$.
\end{lemma}
\begin{proof}
Let $ i : X \hookrightarrow \P^{n+c}$ be the inclusion. Let $h \in H^2(\P^{n+c};\Q)$ be the class of a hyperplane, so that $i^*h=H$. As is well known (see for example \cite[page 548]{es}), the sheaf $i_*\E$ has a linear resolution on $\P^{n+c}$ of the form
$$0 \to \F_c \to \ldots \to \F_1 \to \F_0 \to i_*\E \to 0$$
with
$$\F_k=\O_{\P^{n+c}}(-k)^{\oplus a_k}$$
and $a_k=rd\binom{c}{k}$, for $0 \le k \le c$. It follows that
\begin{equation}
\label{che}
\ch(i_*\E)=\sum\limits_{k=0}^c (-1)^k \ch(\F_k)=rd \sum\limits_{k=0}^c (-1)^k\binom{c}{k}e^{-kh}=rd(1-e^{-h})^c \in H^*(\P^{n+c};\Q).
\end{equation}
Since 
$$N_{X / \P^{n+c}} = \bigoplus\limits_{j=1}^c\O_X(d_j)$$
we have that
\begin{equation}
\label{td}
\td(N_{X / \P^{n+c}})=\prod\limits_{j=1}^c \td(\O_X(d_j))=dH^c \prod\limits_{j=1}^c(1-e^{-d_jH})^{-1}.
\end{equation}
Using \eqref{che}, \eqref{td} and Grothendieck-Riemann-Roch's theorem for a closed embedding \cite[\S 15.2, page 288]{f}, we find that
\begin{equation}
\label{1}
rd(1-e^{-h})^c=\ch(i_*\E)= i_*\left(\td(N_{X / \P^{n+c}})^{-1} \cdot \ch(\E)\right)=i_*\left(\frac{1}{dH^c}\prod\limits_{j=1}^c(1-e^{-d_jH})\cdot \ch(\E)\right).
\end{equation}
Under the given hypotheses on $X$, we have, by \cite[Thm.s (2.6) and (2.11)]{d}, that $i^*: H^{2k}(\P^{n+c};\Q) \cong \Q h^k \to H^{2k}(X;\Q) \cong \Q H^k$ is an isomorphism for $0\le k\le n,\ k \ne \frac{n}{2}$ (in particular for all $k$ if $n$ is odd), while for $n$ even and $k =\frac{n}{2}$, any algebraic class in $H^n(X; \Q)$ is of type $aH^{\frac{n}{2}}$ (see for example \cite[Thm.~1.1]{sp}), hence in particular so is $\ch_{\frac{n}{2}}(\E)$. Therefore, there is $\beta \in H^*(\P^{n+c};\Q)$ such that $\ch(\E)=i^*\beta$. Setting $$\alpha = \frac{1}{dh^c}\prod\limits_{j=1}^c(1-e^{-d_jh})$$
we have that $i^* \alpha = \frac{1}{dH^c}\prod\limits_{j=1}^c(1-e^{-d_jH})$. Therefore \eqref{1} becomes, using $i_*(1)=[X]=dh^c$ and the push-pull formula,
$$rd(1-e^{-h})^c=i_*\left(i^*\alpha \cdot i^*\beta\right)=i_*\left(1 \cdot i^*(\alpha \cdot \beta)\right)=dh^c \alpha \beta= \beta \prod\limits_{j=1}^c(1-e^{-d_jh}).$$
Work in $R=\Q[h]/(h^{n+c+1})$ and put
$$S(h)=\prod_{i=1}^c(1+e^{-h}+\cdots+e^{-(d_i-1)h}).$$
Since $1-e^{-h}=h\,u(h)$ with $u(0)=1$, the preceding equality implies
$$h^c\bigl(\beta S(h)-rd\bigr)=0.$$
The annihilator of $h^c$ in $R$ is $(h^{n+1})$. Moreover, $S(0)=d\ne0$, so $S(h)$ is a unit in $R$. Hence
$$\beta\equiv rd\,S(h)^{-1}\pmod{h^{n+1}}.$$
Pulling back to $X$ and using $H^{n+1}=0$, we obtain
$$\ch(\E)=i^*\beta = rd \prod\limits_{i=1}^c(1+e^{-H}+\cdots+e^{-(d_i-1)H})^{-1}.$$
\end{proof}

We are now ready for the proof of Theorem \ref{uc}.

\renewcommand{\proofname}{Proof of Theorem \ref{uc}}
\begin{proof}
The first goal is to compute $\chi(\ShEnd(\E))$. 

We start by proving (a), hence we assume that either $n$ is odd or $n$ is even and $X$ is very general and not of type $(2), (2,2)$ or, when $n=2$, not of type $(3)$.

By Lemma \ref{ch}, if $H \in H^2(X;\Q)$ is the class of a hyperplane section of $X$, the Chern character of $\E$ is
\begin{equation}
\label{chen}
\ch(\E)=rd \prod\limits_{i=1}^c(1+e^{-H}+\cdots+e^{-(d_i-1)H})^{-1}.
\end{equation}
Since $\ch(\E^*)=\sum\limits_{j=0}^n \ch_j(\E^*)=\sum\limits_{j=0}^n (-1)^j\ch_j(\E)$, and $\ch_j(\E)=q_j H^j$ for some $q_j \in \Q$, $\ch(\E^*)$ can be obtained from $\ch(\E)$ by replacing $H$ with $-H$. Hence, setting
$$\sigma=\sum\limits_{i=1}^c(d_i-1)$$
equation \eqref{chen} gives that
$$\ch(\E^*)=rd \prod\limits_{i=1}^c(1+e^{H}+\cdots+e^{(d_i-1)H})^{-1}
=rd e^{-\sigma H}\prod\limits_{i=1}^c(1+e^{-H}+\cdots+e^{-(d_i-1)H})^{-1}=e^{-\sigma H}\ch(\E)$$
and then
\begin{equation}
\label{chend}
\ch(\ShEnd(\E))=\ch(\E^*)\ch(\E)=e^{-\sigma H}\ch(\E)^2.
\end{equation}
From the Euler sequence
$$0 \to \O_X \to \O_X(1)^{\oplus(n+c+1)} \to {T_{\P^{n+c}}}_{|X} \to 0$$
we find
$$\td({T_{\P^{n+c}}}_{|X})=\td(\O_X(1)^{\oplus(n+c+1)})=\left(\frac{H}{1-e^{-H}}\right)^{n+c+1}$$
and  \eqref{td} gives
$$\td(T_X)=\left(\frac{H}{1-e^{-H}}\right)^{n+c+1}\frac{\prod\limits_{j=1}^c(1-e^{-d_jH})}{dH^c} =\frac{1}{d}\left(\frac{H}{1-e^{-H}}\right)^{n+1}\prod_{i=1}^c(1+e^{-H}+\cdots+e^{-(d_i-1)H}).$$
Consequently, Hirzebruch-Riemann-Roch and \eqref{chend} show that, for any $t \in \Z$, $\chi(\ShEnd(\E)(tH))$ is the degree $n$ part of
$$\begin{aligned}
\ch(\ShEnd(\E)(t))\td(T_X) & =\ch(\ShEnd(\E))\ch(\O_X(t))\td(T_X)= \\
& e^{(t-\sigma)H}\ch(\E)^2 \frac{1}{d}\left(\frac{H}{1-e^{-H}}\right)^{n+1}\prod_{i=1}^c(1+e^{-H}+\cdots+e^{-(d_i-1)H})
\end{aligned}$$
that is, using \eqref{chen}, the degree $n$ part of
$$\frac{r^2de^{(t-\sigma)H}}{\displaystyle\prod_{i=1}^c(1+e^{-H}+\cdots+e^{-(d_i-1)H})}\left(\frac{H}{1-e^{-H}}\right)^{n+1}.$$
Since $H^n=d$, it follows that $\chi(\ShEnd(\E)(t))$ is $r^2d^2$ times the coefficient of $H^n$ in
\begin{equation}
\label{rr}
e^{(t-\sigma)H} \left(\frac{H}{1-e^{-H}}\right)^{n+1}
\frac{1}{\displaystyle\prod_{i=1}^c(1+e^{-H}+\cdots+e^{-(d_i-1)H})}.
\end{equation}
Now, replacing $t=1-x$ in the power series \eqref{c1}, we get
$$\frac{1}{\displaystyle\prod_{i=1}^c(1+t+\cdots+t^{d_i-1})}=\sum\limits_{j \ge 0}c_j(1-t)^j$$
and therefore
$$\frac{1}{\displaystyle\prod_{i=1}^c(1+e^{-H}+\cdots+e^{-(d_i-1)H})}=\sum_{j \ge 0}c_j(1-e^{-H})^j.$$
It follows from \eqref{rr} that $\chi(\ShEnd(\E)(t))$ is $r^2d^2$ times the coefficient of $H^n$ in
\begin{equation}
\label{rr2}
e^{(t-\sigma)H} \left(\frac{H}{1-e^{-H}}\right)^{n+1}\sum_{j \ge 0}c_j(1-e^{-H})^j.
\end{equation}
In the above sum, the parts with $j \ge n+1$ do not contribute to the coefficient of $H^n$. 
Next, assume that $0 \le j \le n$. We claim that the coefficient of $H^n$ in each summand of \eqref{rr2} is $c_j \chi(\O_{\P^{n-j}}(t-\sigma))$.
Indeed, applying Riemann-Roch on $\P^{n-j}$ with $h=\O_{\P^{n-j}}(1)$, we get that $\chi(\O_{\P^{n-j}}(t-\sigma))$ is the coefficient of $h^{n-j}$ in
\begin{equation}
\label{rr3}
\ch(\O_{\P^{n-j}}(t-\sigma))\td(\P^{n-j})=e^{(t-\sigma)h}\left(\frac{h}{1-e^{-h}}\right)^{n-j+1}.
\end{equation}
On the other hand, the identity
$$e^{(t-\sigma)H}\left(\frac{H}{1-e^{-H}}\right)^{n+1}c_j (1-e^{-H})^j=H^j e^{(t-\sigma)H}c_j \left(\frac{H}{1-e^{-H}}\right)^{n-j+1}$$
shows that coefficient of $H^n$ in
$$e^{(t-\sigma)H} \left(\frac{H}{1-e^{-H}}\right)^{n+1} c_j(1-e^{-H})^j$$
is the coefficient of $H^{n-j}$ in 
$$c_je^{(t-\sigma)H}\left(\frac{H}{1-e^{-H}}\right)^{n-j+1}$$
and the latter is $c_j\chi(\O_{\P^{n-j}}(t-\sigma))$ by \eqref{rr3} (note that this holds also for $j=n$, since $\chi(\O_{\P^0}(t-\sigma))=1$). Using \eqref{rr2}, we conclude that
\begin{equation}
\label{che2}
\chi(\ShEnd(\E)(t))=r^2d^2\sum\limits_{j=0}^n c_j \chi(\O_{\P^{n-j}}(t-\sigma)).
\end{equation}
For $0 \le \ell \le n$, choose $t=\sigma-1-\ell$ and set $q=n-j$. We have
$$\chi(\O_{\P^q}(-1-\ell))=(-1)^q \binom{\ell}{q}$$
with the convention that $\binom{\ell}{q}=0$ if $\ell < q$. Therefore \eqref{che2} gives,
\begin{equation}
\label{che3}
\chi(\ShEnd(\E)(\sigma-1-\ell))=r^2d^2\sum\limits_{q=0}^{\ell} (-1)^q c_{n-q} \binom{\ell}{q}.
\end{equation}
We now claim that
\begin{equation}
\label{cjz}
r^2d^2 c_j \in \Z \ \ \hbox{for} \ 0 \le j \le n.
\end{equation}
Indeed, fix $j \in \{0,\ldots,n\}$ and set $\ell = n-j$ in \eqref{che3}. We get
\begin{equation}
\label{che4}
r^2d^2\sum\limits_{q=0}^{n-j} (-1)^q c_{n-q} \binom{n-j}{q}=\chi(\ShEnd(\E)(\sigma-1-n+j)) \in \Z.
\end{equation}
The latter implies \eqref{cjz} by induction on $n-j$: if $n-j=0$, \eqref{che4} reads $r^2d^2c_n \in \Z$. If $n-j \ge 1$, we can write \eqref{che4} as
$$r^2d^2\sum\limits_{q=0}^{n-j-1} (-1)^q c_{n-q} \binom{n-j}{q} + r^2d^2(-1)^{n-j}c_j \in \Z$$
and by induction $r^2d^2 (-1)^q c_{n-q} \in \Z$ for $0 \le q \le n-j-1$, hence $r^2d^2c_j(-1)^{n-j} \in \Z$, giving \eqref{cjz}.

Now set
$$k=\left\lfloor\frac{n}{p-1}\right\rfloor \ \hbox{and} \ j=k(p-1)$$
so that $0 \le j \le n$ and $r^2d^2c_j$ is a nonzero integer by \eqref{nuc} and \eqref{cjz}. 
Consequently, observing that $\nu_p(d)=\nu_p(d_s)$ by hypothesis and using again \eqref{nuc},
$$0 \le \nu_p(r^2d^2c_{k(p-1)})=2\nu_p(r)+2\nu_p(d)+\nu_p(c_{k(p-1)})=2\nu_p(r)+\nu_p(d_s)-k=2\nu_p(r)+\nu_p(d_s)-\left\lfloor\frac{n}{p-1}\right\rfloor.$$
Therefore
$$\nu_p(r) \ge \frac{\big\lfloor \frac{n}{p-1} \big\rfloor-\nu_p(d_s)}{2}$$
and then
$$\nu_p(r) \ge \left\lceil\frac{\big\lfloor \frac{n}{p-1} \big\rfloor-\nu_p(d_s)}{2}\right\rceil=e_{p,n}.$$
This proves (a). 

Now assume that $n$ is even. If $Y \subset \P^{n+c-1}$ is a smooth hyperplane section of $X$, then $\E_{|Y}$ is a rank $r$ Ulrich bundle on $Y$. Therefore, being $n-1$ odd, (a) applied to $Y$ implies that $\prod_{p \in P_{n-1}} p^{e_{p,n-1}}$ divides $r$ and this proves (b).
\end{proof}
\renewcommand{\proofname}{Proof}

\section{The complete intersection of three quadrics}

In this section we prove Corollary \ref{222}.\color{black}

\renewcommand{\proofname}{Proof of Corollary \ref{222}}
\begin{proof}
Set $k=\lfloor \frac{n-1}{4} \rfloor$, so that $n \ge 4k+1$. Let $Y=X \cap H_1 \cap \ldots \cap H_{n-4k-1}$ be a smooth section with $n-4k-1$ general hyperplanes $H_i$, so that $Y \subset \P^{4k+4}$ is a smooth complete intersection of three quadrics and dimension $4k+1 \ge 5$. Also, $\E_{|Y}$ is a rank $r$ Ulrich bundle on $Y$. Therefore, we can assume that $n=4k+1, k \ge 1$ and we need to prove that $2^{2k-1}$ divides $r$.

Note that the proof of Theorem \ref{uc}, until formula \eqref{che3}, does not use the hypothesis $p \nmid d_u, u \ne s$. Hence, it follows by \eqref{che3} with $\ell=2$ that
\begin{equation}
\label{che222}
\chi(\ShEnd(\E))=64r^2\sum\limits_{q=0}^2 (-1)^q c_{n-q} \binom{2}{q}
\end{equation}
where the $c_j$ are defined by \eqref{c1}, that is
\begin{equation}
\label{c1222}
\frac{1}{(2-x)^3}=\sum\limits_{j \ge 0}c_jx^j.
\end{equation}
The binomial series gives
$$\frac{1}{(2-x)^3}=\frac{1}{8}\left(1-\frac{x}{2}\right)^{-3}=\frac{1}{8}\sum\limits_{j \ge 0} \binom{-3}{j}\big(-\frac{x}{2}\big)^j=\sum\limits_{j \ge 0}2^{-j-3}\binom{j+2}{2}x^j$$
hence \eqref{c1222} implies that 
$$c_j=2^{-j-3}\binom{j+2}{2}.$$
It follows from  \eqref{che222} that
$$\begin{aligned}
\chi(\ShEnd(\E))&=64r^2\left(2^{-n-3} \binom{n+2}{2}-2^{-n-1}\binom{n+1}{2}+2^{-n-1}\binom{n}{2}\right)\\
&=\frac{r^2(n^2-5n+2)}{2^{n-2}}=\frac{r^2(8k^2-6k-1)}{2^{4k-2}}.
\end{aligned}$$
Therefore we find that
$$0 \le \nu_2(\chi(\ShEnd(\E)))=2\nu_2(r)-4k+2$$
so that $\nu_2(r) \ge 2k-1$.
\end{proof}
\renewcommand{\proofname}{Proof}

We note the following consequence, used in \cite{lt}.

\begin{remark}
Let $X$ be a smooth complex complete intersection of type $(2,3)$ or $(2,2,2)$ and dimension $n \ge 10$. Let $\E$ be a rank $r$ Ulrich bundle on $X$. Then $r>\frac{2n-8}{3}$.
\end{remark}
Indeed, in the case $(2,3)$, it follows by Theorem \ref{uc} that $r \ge 2^{\lfloor \frac{n-1}{2} \rfloor} > \frac{2n-8}{3}$. In the case $(2,2,2)$, Corollary \ref{222} gives that $2^{2\lfloor \frac{n-1}{4} \rfloor-1} >\frac{2n-8}{3}$.

\end{document}